\documentclass[a4paper,11pt,reqno]{amsart}
\usepackage[pagewise]{lineno}

\usepackage[english]{babel}
\usepackage[latin1]{inputenc}
\usepackage{eucal}
\usepackage{mathrsfs,amsmath,amssymb,latexsym,amsthm,amsfonts}
\usepackage[usenames, dvipsnames]{color}
\usepackage{csquotes}

\usepackage[normalem]{ulem}

\usepackage{float}
\usepackage{graphicx}

\usepackage{graphicx}
\usepackage{latexsym,bm}
\usepackage{indentfirst}

\usepackage{tikz}
\usepackage{pgfplots}
\pgfplotsset{compat=1.15}
\usepackage{mathrsfs}
\usetikzlibrary{arrows}

\title{{On} complete hypersurfaces in Euclidean space with bounded higher order mean curvature }

\author{Fabiani A. Coswosck}
\address{%
	Departamento de Matemática Aplicada\newline  
	\hspace*{0.3cm} Universidade Federal do Espírito Santo/CEUNES\newline 
	\hspace*{0.3cm} São Mateus, ES, Brazil}
\email{\texttt{fcoswosck@gmail.com}}

\author{Roberto Alonso R. N\'u\~nez}
\address{%
	Departamento de Matemática y Estadística\newline
	\hspace*{0.3cm} Universidad Católica San Pablo (UCSP)\newline  
	\hspace*{0.3cm} Arequipa, Per\'u}
\email{\texttt{raroque@ucsp.edu.pe}}

\theoremstyle{definition} 

\newtheorem{Def}{Definition}[section]

\theoremstyle{definition}

\newtheorem{Rem}[Def]{Remark}

\theoremstyle{plain}

\newtheorem{Cor}[Def]{Corollary}
\newtheorem{Teo}[Def]{Theorem}
\newtheorem{Lem}[Def]{Lemma}

\newtheorem*{Corol*}{Corollary}
\newtheorem*{Teo*}{Theorem}

\usepackage{pstricks}

\usepackage{caption}

\begin{document}
	
	\maketitle
	\pagestyle{plain}
	
	\begin{abstract}
		In this paper we establish sharp estimates for the infimum and  supremum of the $k$-th mean curvature and for the squared norm of the second fundamental form of complete oriented hypersurfaces $M^n$ of Euclidean space $\mathbb{R}^{n+1}$, $n\geq 3$, with two distinct principal curvatures, one of them being simple, and bounded $r$-th mean curvature. In particular, we prove that if the $r$-th mean curvature $H_r>0$ is constant for some $1<r<n$ then, for any $1\leq k\leq n$, $k\neq r$, one has  	
		$\inf_M H_k\leq \frac{(n-k)}{n}\left(\frac{nH_r}{n-r}\right)^{k/r}\leq \sup_M H_k$, which extends results due to Wu, Cheng and Al\'ias-Mel\'endez. Moreover, the estimate for $\sup_M H_k$ holds for $r=1$ assuming that the non-simple principal curvature does not vanish on $M$, which complements a result of Al\'ias and Mel\'endez.  The proofs relies on the well known principal curvature theorem by Smyth and Xavier. 		
	\end{abstract}
	
	\section{Introduction} 
	A sharp lower estimate for the supremum of (normalized) scalar curvature $R$ of a complete hypersurface in Euclidean space, with constant mean curvature and two distinct principal curvatures, was established by Al\'ias and Garc\'ia-Mart\'inez \cite{alias2012estimate}, who also  characterized the equality case. 
	More precisely, it was shown that if $M^n$ be a complete hypersurface in $\mathbb{R}^{n+1}$ ($n\geq 3$) with constant mean curvature $H$ and two distinct principal curvatures, one of them being simple, then 
	\begin{equation}\label{RMayor0}
		\sup_M R\geq 0\quad \text{or, equivalently,}\quad \inf_M|A|^2\leq n^2H^2,
	\end{equation}
	where $|A|$ denotes the norm of the second fundamental form of the hypersurface. Moreover, the bounds 
	in (\ref{RMayor0}) are attained if and only if $M^n$ is either a generalized cylinder $\mathbb{R}^{n-1}\times\mathbb{S}^{1}\Big(\frac{1}{n|H|}\Big)$, if $H\neq0$, or a higher dimensional catenoid, if $H=0$.
	
	Afterwards, Al\'ias and Mel\'endez  derived a lower estimate for supremum of $|A|^2$ and extended the second inequality in (\ref{RMayor0}) to a higher order mean curvature. 
	One established in \cite[Theorem 3]{alias2016hypersurfaces} that if  $M^n$ is a complete oriented hypersurface of $\mathbb{R}^{n+1}$ ($n\geq 3$) with  constant $r$-th mean curvature $H_r>0$ for some $1\leq r<n$, and two distinct principal curvatures, one of them being simple, then 
	\begin{equation}\label{tyzz}
		\sup_M |A|^2\geq(n-1)\Big(\frac{nH_r}{n-r}\Big)^{2/r}.  
	\end{equation}
	If $r\neq 1$, it follows from \cite[Theorem 2]{alias2016hypersurfaces} that the infimum of the squared norm of the second fundamental form of $M^n$ satisfies    
	\begin{equation}\label{est_infA_Alias}
		\inf_M |A|^2\leq(n-1)\Big(\frac{nH_r}{n-r}\Big)^{2/r}.  
	\end{equation}
	Moreover, either equality in (\ref{tyzz}) or (\ref{est_infA_Alias}) holds if and only if $M^n$ is isometric to the generalized cylinder $M^n=\mathbb{R}\times\mathbb{S}^{n-1}(\rho)$ with $\rho=\Big(\frac{n-r}{nH_r}\Big)^{1/r}$. 
	
	Further developments on complete hypersurfaces in Euclidean space with constant $r$-th mean curvature $H_r$ and  whose Gauss-Kronecker curvature $H_n$ does not change sign can be found in \cite{alias2019remarks}. For recent results in this direction for  hypersurfaces in Euclidean sphere $\mathbb{S}^{n+1}$, see  \cite{Melendez2023sphere}. 
	We also refer the reader to \cite{gomes2015complete} and the references therein for other related results in  hypersurfaces in space forms.     
	
	In the spirit of the previous results, we establish in this work some estimates concerning  
	a higher order mean curvature and the norm of the second fundamental form of a hypersurface in Euclidean space, with two distinct principal curvatures. 
	We begin with  
	an extension to the first inequality in (\ref{RMayor0}):  
	
	\begin{Teo}\label{thmP1}
		Let $n\geq 3$ and let $M^n$ be a complete oriented hypersurface of $\mathbb{R}^{n+1}$ with bounded mean curvature $H$ that does not change sign and two distinct principal curvatures, one of them being simple. If we choose an orientation such that $H\geq 0$, then for every $1<k\leq n$, we have 
		\begin{equation}\label{desigualT1}
			\sup_M H_k\geq 0.
		\end{equation}
		Moreover, if $H$ is constant, then the equality holds in (\ref{desigualT1}) if and only if $M^n$ is either isometric to the generalized cylinder $\mathbb{R}^{n-1}\times\mathbb{S}^{1}\Big(\frac{1}{n H}\Big)$ if $H\neq 0$ and $1<k\leq n$ or to the generalized cylinder  $ \mathbb{R}\times \mathbb{S}^{n-1}\left(\frac{n-1}{nH}\right)$ if $H\neq 0$ and $k=n$, or to a higher dimensional catenoid if $H=0$. 
	\end{Teo}
	
	The inequality (\ref{desigualT1}) in Theorem~\ref{thmP1} remains valid when both principal curvatures have multiplicity greater than one and $H$ is constant. 
	Indeed, by combining the assumption that the mean curvature is constant with Otsuki's well-known result \cite{OTK}, one obtains that the corresponding principal distributions are completely integrable, and each principal curvature is constant along their integral leaves. 
	Hence, both principal curvatures are constant, so the hypersurface is isoparametric and from the classical results of Levi-Civita \cite{levi1937famiglie} and Segre \cite{segre1938famiglie}, 
	is isometric to a generalized cylinder. 	
	
	\begin{Rem}\label{remarkreven}		 
		When $k$ is even, from \cite[Proposition 5]{alias2016hypersurfaces}, there exists no complete hypersurface $M^n$ in $\mathbb{R}^{n+1}$ $(n\geq 3)$, with $\sup_M H_k<0$ and two distinct  principal curvatures, one of them being simple. In particular, in Theorem~\ref{thmP1}, no assumption on the mean curvature is required.  
		By the same reason, by replacing $H_r>0$ with $H_r\neq 0$ in Theorems~\ref{thmP2} and \ref{thmP3} below, the assumptions of the theorems are automatically satisfied when $r$ is even. 	
	\end{Rem}
	
	When the higher order mean curvature $H_r$ is a positive constant for some $r$, $1\leq r<n$, 
	we obtain the following estimate to the supremum of $H_k$, for $k\neq r$. 
	
	\begin{Teo}\label{thmP2} 
		Let $n\geq 3$ and $1\leq r< n$. Let $M^n$ be a complete oriented hypersurface of $\mathbb{R}^{n+1}$ with constant $r$-th mean curvature $H_r>0$ and two distinct principal curvatures, one of them being simple. In the case $r=1$, also assume that the non-simple principal curvature does not vanish on $M$. If $1\leq k\leq n$ and $k\neq r$, then 	
		\begin{equation}\label{keyZ200}
			\sup_M H_k\geq \frac{(n-k)}{n}\left(\frac{nH_r}{n-r}\right)^{k/r}.
		\end{equation}
		Moreover, the equality holds in (\ref{keyZ200}) if and only if $M^n$ is isometric to the generalized cylinder $\mathbb{R}\times\mathbb{S}^{n-1}\left(\rho\right)$ with $\rho=\left(\dfrac{n-r}{nH_r}\right)^{1/r}$.
	\end{Teo} 
	When $r=1$, the estimate (\ref{keyZ200}) provides a refinement of Theorem~\ref{thmP1} if one further assumes that $H>0$ and that the non-simple principal curvature does not vanish on $M$:  	
	
	\begin{Cor}\label{corhighercurvature}
		Let $M^n$ be a complete oriented hypersurface of $\mathbb{R}^{n+1}$ ($n\geq 3$) with constant mean curvature $H>0$ and two distinct principal curvatures, one of them being simple. Assume that the  non-simple principal curvature does not vanish on $M$. If $1<k\leq n$, then 	
		\begin{equation*}
			\sup_M H_k\geq \frac{(n-k)}{n}\left(\frac{nH}{n-1}\right)^{k}.
		\end{equation*}
		Moreover, the equality holds if and only if $M^n$ is isometric to the generalized cylinder $\mathbb{R}\times\mathbb{S}^{n-1}\left(\dfrac{n-1}{nH}\right)$. 
	\end{Cor} 
	Applying Corollary~\ref{corhighercurvature} with $k=2$ and using  $H_2=R$ (see Eq. (\ref{Hr})), we obtain 	
	\begin{equation*}
		\sup_M R\geq \frac{n(n-2)H^2}{(n-1)^2}. 
	\end{equation*} 
	It then follows from the identity $n^2H^2=|A|^2+n(n-1)R$ (see Eq. (\ref{EqGauss})) that 
	\begin{equation*}
		\inf_M |A|^2\leq \frac{n^{2}H^{2}}{n-1},  
	\end{equation*}	
	which generalizes and improves the result for infimum of the  squared norm of the second fundamental form given in (\ref{RMayor0}) when $H\neq 0$ ($|A|$ and $R$ are independent of the orientation), by assuming that the non-simple principal curvature does not vanish on $M$. This also gives sufficient conditions under which inequality (\ref{est_infA_Alias}) holds for $r=1$ and complements \cite[Theorem 2]{alias2016hypersurfaces}. The preceding discussion can be summarized in the following corollary.  
	
	\begin{Cor}\label{corfundform}
		Let $M^n$ be a complete oriented hypersurface of $\mathbb{R}^{n+1}$ ($n\geq 3$) with nonzero constant mean curvature $H$ and two distinct principal curvatures, one of them being simple. If the non-simple principal curvature does not vanish on $M$, then  	
		\begin{equation*}
			\inf_M |A|^2\leq \frac{n^2 H^2}{n-1}.
		\end{equation*}
		Moreover, the equality holds if and only if $M^n$ is isometric to the generalized cylinder $\mathbb{R}\times\mathbb{S}^{n-1}\left(\dfrac{n-1}{nH}\right)$. 
	\end{Cor}
	
	In contrast with Theorem~\ref{thmP2}, the following upper estimate for the infimum of the $k$-th mean curvature requires no additional assumptions on the principal curvatures for $r=1$.
	
	\begin{Teo}\label{thmP3} 
		Let $n\geq 3$ and $1\leq r< n$. Let $M^n$ be a complete oriented hypersurface of $\mathbb{R}^{n+1}$ with constant $r$-th mean curvature $H_r>0$ and two distinct principal curvatures, one of them being simple. If $1\leq k\leq n$ and $k\neq r$, then 	
		\begin{equation}\label{keyZ100}
			\inf_M H_k\leq \frac{(n-k)}{n}\left(\frac{nH_r}{n-r}\right)^{k/r}.
		\end{equation}
		Moreover, for $k\neq n$ or $r\neq 1$, the equality holds in (\ref{keyZ100}) if and only if $M^n$ is isometric to the generalized cylinder $\mathbb{R}\times\mathbb{S}^{n-1}\left(\rho\right)$ with $\rho=\left(\dfrac{n-r}{nH_r}\right)^{1/r}$. In the case $k=n$ and $r=1$, the same equivalence holds provided that the non-simple principal curvature does not vanish on $M$. 
	\end{Teo} 
	When $r=1$ and $k=2$, the estimate for $H_2=R$ provided by the above  theorem coincides 
	with the one given in (\ref{tyzz}). Indeed, as in the preceding discussion, 
	this follows from the identity 
	$n^2H^2=|A|^2+n(n-1)R$, which allows the equivalence between  
	the estimate for $\sup_M |A|^2$ and the corresponding estimate for $\inf_M R$ to be established.   
	
	In Theorems \ref{thmP2} and \ref{thmP3}, the case $r=n$ was recently characterized by Mel\'endez in \cite[Theorem $3$]{Melendez2022jellett}, under the assumption that the constant Gauss-Kronecker curvature $H_n$ is nonnegative. It was proved  that $H_n=0$ and the hypersurface is isometric to either a cylinder over a curve, or to a right circular cylinder $\mathbb{R}\times\mathbb{S}^{n-1}(\rho)$, $\rho>0$. 
	
	The next result gives an estimate  
	for the squared norm of the shape operator  
	assuming that the $r$-th mean curvature is bounded and that $M^n$ is  noncompact and not diffeomorphic to Euclidean space $\mathbb{R}^{n}$. 
	\begin{Teo}\label{HrboundedFormOperator}
		Let $n\geq 3$ and $1<r<n$. Let $M^n$ be a complete noncompact oriented hypersurface of $\mathbb{R}^{n+1}$, with two distinct principal curvatures, one of them being simple. If $M^n$ is not diffeomorphic to $\mathbb{R}^n$ and the $r$-th mean curvature $H_r$ is bounded with $\inf_{M} H_r>0$, then both of the following estimates hold: 
		\begin{equation}\label{estimateA}
			\inf_M |A|^2\leq \left(\frac{n\sup_{M} H_r}{n-r}\right)^{{2}/{r}}\left[(n-1) +\left(\frac{n-r}{r}\right)^2\left(\frac{\inf_{M} H_r}{\sup_{M} H_r}-1\right)^2\right],  
		\end{equation} 
		\begin{equation}\label{estimateB}
			\sup_M |A|^2\geq (n-1)\left(\frac{n\inf_{M} H_r}{n-r}\right)^{{2}/{r}}.\hspace{5.7cm} 
		\end{equation}
		Moreover, the estimate (\ref{estimateB}) remains valid when  $r=1$, whereas the estimate (\ref{estimateA}) holds for $r=1$, if one further assumes that the non-simple curvature does not vanish on $M$. 	
	\end{Teo} 
	When $H_r$ is a positive constant, the estimates provided by Theorem~\ref{HrboundedFormOperator} are precisely those given in (\ref{tyzz}) and (\ref{est_infA_Alias}).  
	Moreover, in this case, all of the hypersurfaces 
	are rotational. In fact, the assumptions of the theorem 
	allow us to assume that the principal curvature with multiplicitie $n-1$ is positive at every point of the hypersurface and to express the simple principal curvature in terms of the  non-simple 
	(see the proof of Lemma~\ref{lemaHrconst} below). Therefore, the classical result of do Carmo and Dajczer on rotational hypersurfaces \cite[Theorem 4.2]{do1983rotation} applies, from which the result follows. 
	Additionally, do Carmo and Dajczer establish that a connected oriented rotational hypersurface $M^n$ immersed into  $\mathbb{R}^{n+1}$ is constructed by taking the orbit of a profile curve $\mathcal{C}$, under the orthogonal transformations of $\mathbb{R}^{n+1}$ leaving fixed an axis (rotation axis), that does not meet the curve. Without loss of generality, let  	 
	$\alpha(s) = (x(s),0,...,0,z(s))$ be a parametrization of $\mathcal{C}$ such that $\|\alpha'(s)\|=1$ and $z(s)>0$ for all $s$. The rotational hypersurface $M^n$ can be parametrized by 
	\begin{equation*}\label{parametrizationHomeo}
		\phi(s,p) = (x(s)\psi(p), z(s)), 
	\end{equation*}
	where $\psi$ is an orthogonal parametrization of the unit sphere $\mathbb{S}^{n-1}$ (see equation $(2.11)$ in \cite{do1983rotation}). Therefore, if $H_r$ is a positive constant and the noncompactness assumption on the complete hypersurface $M^n$ is removed, $\phi$ give a homeomorphism between $M^n$ and  $\mathbb{R}\times\mathbb{S}^{n-1}$ (hence, $M^n$ is not diffeomorphic to $\mathbb{R}^n$) and Theorem~\ref{HrboundedFormOperator} becomes an extension of estimates of Theorems $1$ and $2$ of \cite{alias2016hypersurfaces}. 
	
	The Section~\ref{section8} is dedicated to applications. In Subsection~\ref{application1}, we obtain a result due to  Wu \cite{wu2010hypersurfaces} concerning the squared norm of the shape operator, by combining Theorems~\ref{thmP1} and \ref{thmP3} (see Corollaries~\ref{corolarioHr} and \ref{CorolarioisometriaHr}). In Subsection~\ref{application2}, we discuss an extension of Klotz--Osserman theorem \cite{klotzosserman1966} and Al\'ias--Mel\'endez's theorem \cite{alias2016hypersurfaces}, and present an extension (see Corollary~\ref{corolarioHrEqui}) of results due to Cheng \cite{cheng2002complete}. 
	
	\section{Main ingredients}\label{section2}
	
	Let $M^n$ be an oriented hypersurface immersed in Euclidean space $\mathbb{R}^{n+1}$ and denote by $A$ the shape operator of the immersion with respect to a global unit normal vector field on $M^n$. Denote by $\lambda_1,...,\lambda_n$ the principal curvatures of $M^n$. The squared norm $|A|^2$ of shape operator $A$ is defined to be the trace of operator $A^2$, namely 
	\begin{equation}\label{NormaA}
		|A|^2 = \sum_{i=1}^{n} \lambda_i ^2. 
	\end{equation} 
	The $r$-th mean curvature $H_r$, $1\leq r\leq n$, of the immersion is defined by 
	\begin{equation}\label{Hr}
		\binom{n}{r} H_r=S_r:=\sum_{i_{1}<\ldots<i_r}\lambda_{i_1}\ldots\lambda_{i_r}.
	\end{equation}
	In particular, $H_1$ is the mean curvature $H$, $H_n$ the  Gauss-Kronecker curvature of the immersion and $H_2$ the normalized scalar curvature $R$ of $M^n$.  From (\ref{NormaA}) and (\ref{Hr}), we obtain
	\begin{equation}\label{EqGauss}
		n^2H^2=\left(\sum_{i=1}^n\lambda_i\right)^2=\sum_{i=1}^n\lambda_i^2+\sum_{i\neq j}\lambda_i\lambda_j=|A|^2+n(n-1)R.
	\end{equation}
	
	An important tool for the proofs of our results is the following well known result of Smyth and Xavier \cite{smyth1987efimov}. 
	
	\noindent{\bf The principal curvature theorem.}
	{\it Let $M^n$ be a complete orientable Riemannian manifold , and $f:M^n\to\mathbb R^{n+1}$ be a isometric immersion such that $f(M^n)$ is not a hyperplane. Let $\Lambda\subset\mathbb R$ be the set of nonzero values assumed by the principal curvatures of shape operator $A$ and let $\Lambda^{\pm}=\Lambda\cap\mathbb R^{\pm}$.
		\begin{enumerate}
			\item [(i)] If $\Lambda^{+}\neq\emptyset$ and $\Lambda^{-}\neq\emptyset$, then $\emph{inf }\Lambda^{+}=0=\emph{sup }\Lambda^{-}$.
			\item [(ii)] If $\Lambda^{+}$ or $\Lambda^{-}$ is empty, then $\overline{\Lambda}$ is connected.
	\end{enumerate}}	 
	
	\begin{Rem}\label{RemarklemmaAliasMelendez}
		Throughout this paper we will use the following argument, which appears in the proof of Lemma $8$ of \cite{alias2016hypersurfaces}: given a hypersurface $M$ of $\mathbb{R}^{n+1}$ with two distinct principal curvatures $\lambda$ and $\mu$ with multiplicities $(n-1)$ and $1$, consider a local orthonormal frame $e_1,...,e_n$ on a neighborhood of a point $p$, with $Ae_i=\lambda e_i$, for $i=1,...,n-1$ and $Ae_n=\mu e_n$ at $p$, where $A$ is the second fundamental form of $M$. At $p$, the sectional curvature of the plane generated by $u$ and $v$ satisfies 
		\begin{equation*}
			K_M(u\wedge v) = \lambda^2+\lambda(\mu-\lambda)(u^2_n+v^2_n),   
		\end{equation*} 
		where $u=\sum_{i=1}^{n}u_i e_i$ and $v=\sum_{i=1}^{n}v_i e_i$, with $|u|=|v|=1$ and $\left\langle u,v\right\rangle=0$. For the method of Lagrange multipliers, one shows that $u_i^2+v_i^2\leq 1$ for every $i=1,...,n$. 
	\end{Rem}
	
	The following lemma will be useful in the subsequent sections.  
	\begin{Lem}\label{lemasectionalcurvatureCauchySchwartz}
		Let $M^n$ be a complete oriented hypersurface immersed in  $\mathbb{R}^{n+1}$. If the principal curvatures $\lambda_i$ are nonnegative (positive) for all $i=1,...,n$, then the sectional curvature $K_M$ of $M^n$ are nonnegative (positive) on $M^n$. 
	\end{Lem}
	
	\begin{proof}
		Let $p\in M$ be arbitrary and let $\{e_1,...,e_n\}$ be a  orthonormal basis of $T_p M$, with $Ae_i=\lambda_i e_i$, for $i=1,...,n$, where $A$ is the second fundamental form of $M$. Consider arbitrarly orthonormal vectors $u=\sum_{i=1}^{n}u_i e_i$ and $v=\sum_{i=1}^{n}v_i e_i$. Since the principal curvature $\lambda_i$ is nonnegative for all $i=1,...,n$, it follows from Gauss formula and the Cauchy-Schwarz inequality that
		\begin{equation}\label{cauchySchwartz}
			K_M(u\wedge v) = \left(\sum_{i=1}^{n}\lambda_i u^2_i\right)\left(\sum_{i=1}^{n}\lambda_i v^2_i\right) - \left(\sum_{i=1}^{n}\lambda_i u_i v_i\right)^2\geq 0.  
		\end{equation}
		Since $p\in M^n$ is arbitrary, all sectional curvatures are nonnegative on $M^n$. Moreover, equality in $(\ref{cauchySchwartz})$ holds if and only if there exists a constant $c\in\mathbb{R}$ such that $(\sqrt{\lambda_1}u_1, ..., \sqrt{\lambda_n}u_n) = c (\sqrt{\lambda_1}v_1,...,\sqrt{\lambda_n}v_n)$. Hence,  the inequality in $(\ref{cauchySchwartz})$ is strict whenever the principal curvatures are positive. Otherwise, the vectors $u$ and $v$ would be parallel, leading to a contradition.  
	\end{proof}
	
	Finally, we shall use an auxiliary topological result for complete, noncompact Riemannian manifolds with nonnegative sectional curvature, which follows from Perelman's proof of the soul conjecture of Cheeger and Gromoll \cite{perelman1994proof}. It can be stated as follows.  
	
	\begin{Lem}\label{lemaPerelman}
		Let $M^n$ be a complete, connected and noncompact Riemannian manifold with
		non-negative sectional curvature containing a point where all the sectional curvatures are strictly positive in all sections directions. Then the soul of $M^n$ is a point; equivalently, $M^n$ is diffeomorphic to $\mathbb{R}^n$.
	\end{Lem}
	
	\section{Proof of Theorem~\ref{thmP1}}\label{section3}		
	
	First, assume that
	\begin{equation*}
		\lambda_1=\ldots=\lambda_l=\lambda<\mu=\lambda_{l+1}=\ldots=\lambda_n,
	\end{equation*} 
	are the principal curvatures of $M^n$, where $l=1$ or $l=n-1$.
	It follows from (\ref{Hr}) that
	\begin{equation}\label{formulaSr}
		S_k=\binom{n}{k} H_k=\sum_{i=0}^k{l \choose k-i}{n-l 	\choose i}\lambda^{k-i}\mu^{i}, 
	\end{equation}
	where $\displaystyle\binom{i}{j}=0$, if $i<j$. 
	Hence, for $l=1$, we obtain
	\begin{eqnarray}\label{kum1}
		nH_k=k\lambda \mu^{k-1}+(n-k)\mu^k,   
	\end{eqnarray}
	whereas, for $l=n-1$, one has 
	\begin{eqnarray}\label{kum2}
		nH_k=(n-k)\lambda^{k}+k\lambda^{k-1}\mu. 
	\end{eqnarray}
	On the other hand, 
	\begin{equation*}
		0\leq nH=l\lambda+(n-l)\mu<l\mu+(n-l)\mu=n\mu.
	\end{equation*}
	Hence,
	\begin{equation}\label{mupositivo}
		\mu>H\geq 0.
	\end{equation}
	We have two cases to consider. 
	
	\noindent{\bf Case 1.} Suppose that 
	\begin{equation*}
		\lambda\geq0\; \text{ on }\; M. 
	\end{equation*}
	In this case, the mean curvature satisfies   
	\begin{equation*}
		nH=l\lambda+(n-l)\mu>l\lambda+(n-l)\lambda=n\lambda\geq0,
	\end{equation*}
	and thus $H>0$. By (\ref{formulaSr}), it holds that  
	\begin{equation}\label{Srpositivo}
		S_k\geq0\; \text{ on }\; M. 
	\end{equation}
	In particular,   
	\begin{equation*}
		\sup_M H_k\geq0  
	\end{equation*}
	and the inequality (\ref{desigualT1}) of the theorem is proved in this case. 
	
	In order to characterize the equality, suppose that $H$ is constant and $\sup_M H_k=0$. By (\ref{Srpositivo}), $S_k$ vanishes identically on $M$. When $l=1$, combining  (\ref{kum1}) with $\mu>\lambda\geq0$, one has 
	\begin{equation*}
		\lambda\equiv 0\quad\text{and}\quad k=n.
	\end{equation*}
	Hence, 
	\begin{equation*}
		\lambda_1=\lambda\equiv 0<\lambda_{2}=\ldots=\lambda_n=\mu\equiv\frac{nH}{n-1}. 
	\end{equation*}
	From the classical results of Levi-Civita \cite{levi1937famiglie} and Segre \cite{segre1938famiglie} on isoparametric hypersurfaces on Euclidean space, 
	one concludes that 
	\begin{equation*}
		M^n=\mathbb{R}\times\mathbb{S}^{n-1}\Big(\frac{n-1}{nH}\Big)\quad\text{and}\quad k=n. 
	\end{equation*}
	
	When $l=n-1$, it follows from (\ref{kum2}) and  $\mu>\lambda\geq 0$ that 
	\begin{equation*}
		\lambda_1=\ldots=\lambda_{n-1}=\lambda\equiv 0<\lambda_{n}=\mu\equiv nH. 
	\end{equation*}
	Using again the result of Levi-Civita \cite{levi1937famiglie} and Segre \cite{segre1938famiglie}, we obtain  
	\begin{equation*}
		M^n=\mathbb{R}^{n-1}\times\mathbb{S}^1\Big(\frac{1}{nH}\Big)\quad\text{and}\quad 1< k\leq n. 
	\end{equation*}
	
	\noindent{\bf Case 2.} There exists $p\in M$ such that $\lambda(p)<0$. 
	
	Suppose first that $\inf_M H>0$. By the principal curvature theorem and since $\mu>H\geq \inf_M H>0$, there exists $q\in M$ such that 
	\begin{equation*}
		0<\lambda(q)<\frac{\inf_M H}{2}. 
	\end{equation*}
	The choice of $(\inf_MH)/2$ ensures that the positive curvature sufficiently close to zero is $\lambda(q)$.  
	It follows from (\ref{formulaSr}) and (\ref{mupositivo}) that
	\begin{equation}\label{Hposit}
		\sup_M H_k\geq H_k(q)>0.
	\end{equation}
	Assume now that $\inf_M H=0$. From (\ref{mupositivo}), one has $\mu>H\geq \inf_M H=0$ on $M$. By the principal curvature theorem there exists a sequence $(p_j)$ on $M$ such that 
	\begin{equation*} 
		\lambda(p_j)\to 0. 
	\end{equation*} 
	From $nH=l\lambda+(n-l)\mu$ and the boundedness
	of $H$, we deduce that the sequence $(\mu(p_j))$
	is positive and bounded. Without loss of generality,
	we may assume that $(\mu(p_j))$ converges, with
	$\lim\limits_{j\to\infty}\mu(p_j)\geq 0$. Hence, when $l=1$, it follows from (\ref{kum1}) that 
	\begin{equation*}
		nH_k(p_j)=k\lambda\mu^{k-1}(p_j)+(n-k)\mu^k(p_j)>k\lambda\mu^{k-1}(p_j) 
	\end{equation*}
	and then 
	\begin{equation*}
		\sup_M H_k\geq \lim\limits_{j\to \infty}H_k(p_j)\geq 0, 
	\end{equation*}
	whereas, when $l=n-1$, it follows from (\ref{kum2}) that
	\begin{equation*}
		\lim\limits_{j\to \infty}nH_k(p_j)=\lim\limits_{j\to \infty}\left((n-k)\lambda^k(p_j)+k\lambda^{k-1}\mu(p_j)\right)=0,  
	\end{equation*}
	and we also have  
	\begin{equation*}
		\sup_M H_k\geq 0. 
	\end{equation*}
	Finally, assume that $H$ is constant and $\sup_M H_k=0$. From (\ref{Hposit}) the mean curvature cannot be positive. Therefore, $M^n$ must be minimal. Since one of the principal curvatures is simple and $M^n$ is minimal, the hypersurface is isometric to a higher dimensional catenoid \cite[Corollary 4.4]{do1983rotation}. 
	This proves Theorem~\ref{thmP1}.
	\qed	
	
	\section{Constant higher order mean curvature}\label{section4}	
	
	In our next lemma, we use some ideas that appeared in the proof of \cite{alias2016hypersurfaces}[Theorem $2$].   
	
	\begin{Lem}\label{lemaHrconst}
		Let $n\geq 3$ and $1\leq r<n$. Let $M^n$ be a complete oriented hypersurface of $\mathbb{R}^{n+1}$ with constant $r$-th mean curvature $H_r >0$ and two distinct principal curvatures $\mu$ and $\lambda$, where $\mu$ is simple. In the case $r=1$, also assume that $\lambda\neq 0$ on $M$. Then, $\lambda> H_r ^{1/r}$ on $M$ and one of the following holds:   
		\begin{itemize}
			\item[$i)$] $M^n$ is isometric to the generalized cylinder $\mathbb{R}\times\mathbb{S}^{n-1}(\rho)$, with $\displaystyle \rho = \left(\frac{n-r}{nH_r}\right)^{1/r}$.    
			\item[$ii)$] The function $\lambda -\left(\frac{nH_r}{n-r}\right)^{1/r}$ changes sign on $M$.  
		\end{itemize} 
	\end{Lem} 
	
	\begin{proof}  	
		From (\ref{Hr}), the $r$-th mean curvature of $M$ is given by
		\begin{eqnarray}\label{pri33}
			nH_r=\lambda^{r-1}[r\mu+(n-r)\lambda]
		\end{eqnarray}
		and then
		\begin{eqnarray}\label{pri44}
			\mu(\lambda)=\frac{nH_r}{r\lambda^{r-1}}-\frac{(n-r)\lambda}{r}.
		\end{eqnarray}
		
		Note that the function $\lambda\mapsto\mu(\lambda)$ is decreasing for $\lambda>0$ for every $r$ such that $1\leq r<n$. 
		
		\noindent We claim that we may always assume $\lambda>0$ on $M$ for any $r\geq 1$. Indeed, we first consider the case $r>1$. 
		It follows from $(\ref{pri33})$ and $H_r>0$ that 
		\begin{equation*}
			\lambda\neq 0\quad \text{on }M.  
		\end{equation*}		
		When $r$ is even, since the principal curvature $\lambda$ does not vanish on $M$ and the sign of $H_r$ does not depend on the choice of the orientation, we may always choose the orientation on $M$ for which $\lambda>0$ on $M$. On the other hand, when $r$ is odd the case $\lambda<0$ cannot occur. Actually, if $r$ is odd it follows from (\ref{pri44}) that the global minimum of $\mu(\lambda)$ for $\lambda<0$ is attained at 
		\begin{equation*} 
			\lambda_0=-\left(\frac{n(r-1)H_r}{n-r}\right)^{1/r}
		\end{equation*}
		with 
		\begin{equation*}
			\min_{\lambda<0}\mu(\lambda)=\mu(\lambda_0)>0. 
		\end{equation*}
		Hence, if $\lambda<0$ on $M$ we get that $\Lambda^+$ and $\Lambda^-$ are both non-empty with $\inf_M\Lambda^+\geq \mu(\lambda_0)>0$, which contradicts the principal curvature theorem. 
		
		It remains to consider the case $r=1$.   
		By hypothesis, $\lambda$ does not vanish on $M$. Moreover, if $\lambda<0$ on $M$, from $nH = \mu + (n-1)\lambda$, one has 
		\begin{equation*}
			0<nH<\mu \;\text{ on } \;M, 
		\end{equation*} 
		that is, 
		\begin{equation*}
			\Lambda^{+}\neq \emptyset, \; \Lambda^{-}\neq \emptyset \; \text{ and }\; \inf \Lambda^{+}\geq nH>0, 
		\end{equation*} 
		which contradicts the principal curvature theorem. Therefore, by continuity, $\lambda>0$ on $M$. This proves the claim. 
		
		Furthermore, for any $r$ with $1\leq r<n$, we have    $\lambda\neq H_r ^{1/r}$ on $M$. In fact, if exists $p_0\in M$ such that $\lambda(p_0)= H_r ^{1/r}$, it has 
		\begin{equation*}
			\begin{aligned}
				\mu(p_0) &= \frac{n H_r}{r ({\lambda(p_0)})^{r-1}} - \frac{(n-r)}{r}\lambda(p_0) = {H_r}^{1/r} = \lambda(p_0). 
			\end{aligned}
		\end{equation*} 
		This cannot occur since $\lambda\neq\mu$,  
		which establishes the assertion. 
		
		We now prove that $0<\lambda<H_r ^{1/r}$ on $M$ cannot occur. Indeed, since $\lambda\mapsto\mu(\lambda)$ is decreasing for $\lambda>0$, we have $\mu(\lambda)>\mu(H_r ^{1/r})=H_r ^{1/r}>\lambda>0$ on $M$. Therefore, both principal curvatures are positive on $M$. 		
		By Lemma~\ref{lemasectionalcurvatureCauchySchwartz}, all sectional curvatures are positive on $M$. 	 		
		As $H_r$ is a positive constant, by P. Hartmann \cite{Hartman1978mthcurvature}, $M^n$ is isometric to the generalized cylinder $\mathbb{R}^{n-l}\times\mathbb{S}^{l}(\rho)$, with $r\leq l\leq n$. Thus,  
		$M^n$ is isometric to 
		$\mathbb{S}^{n}(\rho)$, where $\mu = \lambda = 1/\rho$, which contradicts $\lambda\neq\mu$. 
		
		Combining the previous results we conclude that $\lambda>H_r ^{1/r}$ on $M$. 
		
		We now proceed to the proof of the main result.  
		Suppose that $ii)$ is false. In this case, we will show that $i)$ holds. 
		
		By the preceding statement, assume that $\lambda>H_r ^{1/r}$ on $M$ for any $r\geq 1$. 
		The following two  situations may occur: 
		
		\begin{itemize}
			\item[$1)$] $H_r ^{1/r}<\lambda\leq \left(\frac{nH_r}{n-r}\right)^{1/r}$ on $M$.  
			\item[$2)$] $\lambda\geq\left(\frac{nH_r}{n-r}\right)^{1/r}$ on $M$. 
		\end{itemize} 
		
		Assuming $1)$, since the function $\lambda\mapsto\mu(\lambda)$ is decreasing for  $\lambda>0$, we obtain   
		\begin{equation*}
			H_r ^{1/r}=\mu(H_r ^{1/r})>\mu(\lambda)\geq \mu\left(\left(\frac{n H_r}{n-r}\right)^{{1}/{r}}\right) = 0 \; \text{ on } M.     
		\end{equation*}
		Thus, the principal curvature $\mu$ is nonnegative on $M$. 
		From Lemma~\ref{lemasectionalcurvatureCauchySchwartz}, all sectional curvatures are nonnegative on $M$.  
		By P. Hartmann, we conclude that $M$ is isometric to the generalized cylinder $\mathbb{R}^{n-l}\times\mathbb{S}^{l}(\rho)$, with $r\leq l\leq n$. If $l=r=1$,   
		the non-simple principal curvature $\lambda$ vanishes identically on $M$, which contradicts the hypothesis.  Otherwise, since the principal curvature $\mu$ is simple and $H_r>0$, one has $l=n-1$ and $M^n$ is isometric to $\mathbb{R}\times\mathbb{S}^{n-1}(\rho)$,   
		with $\rho = \left(\frac{n-r}{nH_r}\right)^{1/r}$. 
		
		Finally, suppose case $2)$, that is $\lambda\geq \left(\frac{nH_r}{n-r}\right)^{1/r}$ on $M$.  
		Since the function $\lambda\mapsto\mu(\lambda)$ is decreasing for  $\lambda>0$,  
		we have $\mu(\lambda)\leq 0$ on $M$. Therefore, if $\mu<0$ in some point of $M$, one has $\Lambda^{-}$ and $\Lambda^{+}$ are both non-empty with $\displaystyle\inf \Lambda^{+}\geq \left(\frac{n H_r}{n-r}\right)^{{1}/{r}}$, which contradicts the principal curvature theorem. 
		Otherwise, if $\mu(\lambda)=0$ on $M$, then $\lambda$ is constant equal to $ \left(\frac{nH_r}{n-r}\right)^{1/r}$. In other words, $M^n$ is an isoparametric hypersurface and by the classical results on isoparametric hypersurfaces in Euclidean space \cite{levi1937famiglie, segre1938famiglie}, $M^n$ is isometric to the cylinder $\mathbb{R}\times\mathbb{S}^{n-1}(\rho)$ with $\rho = \left(\frac{n-r}{nH_r}\right)^{1/r}$, which establishes the lemma.  
	\end{proof}	
	
	The proofs of Theorems~\ref{thmP2} and \ref{thmP3} are very similar, differing essentially in  their final steps. We therefore provide a joint proof, indicating the differences where necessary. 
	\section{Proofs of Theorems~\ref{thmP2} and \ref{thmP3}}\label{section5}	  
	
	Let $\lambda$ and $\mu$ denote the distinct principal curvatures of $M^n$, where $\mu$ is simple. When $r=1$ and $\lambda$ vanishes at some point $p\in M$, since $k\neq r$ one has, by (\ref{pri33}), 
	\begin{equation}\label{infimozero}
		\inf_{M} H_k\leq H_k(p)=(\lambda(p))^{k-1}\left[k\mu(p)+(n-k)\lambda(p)\right]=0  
	\end{equation}
	and (\ref*{keyZ100})  
	trivially holds. Hence, the first part of Theorem~\ref{thmP3} follows in this case. 
	
	Otherwise, we shall prove that the estimates for $\sup_{M} H_k$ and $\inf_{M} H_k$ given by (\ref*{keyZ200}) and (\ref*{keyZ100}) in Theorems~\ref{thmP2} and \ref{thmP3} hold. 
	Indeed, by Lemma~\ref{lemaHrconst}, we can assume  that $\lambda >H_r ^{1/r}$ on $M$ for any $r\geq 1$ (with the additional assumption that $\lambda$ does not vanish on $M$ when $r=1$). From (\ref{pri33}) and (\ref{pri44}), we have 
	\begin{equation*}
		\begin{aligned}
			nH_k &= \lambda^{k-1}\left[k\mu+(n-k)\lambda\right]\\
			&=\lambda^{k-1}\left[\frac{knH_r}{r\lambda^{r-1}}-\frac{k(n-r)\lambda}{r}+(n-k)\lambda\right]\\
			&=\lambda^{k-1}\left[\frac{knH_r}{r\lambda^{r-1}}-\frac{n(k-r)\lambda}{r}\right]\\
			&=\frac{\lambda^{k-r}}{r}\left[knH_r-n(k-r)\lambda^r\right]. 
		\end{aligned}
	\end{equation*}	
	
\begin{figure}[ht]	
		\includegraphics[width=0.45\textwidth]{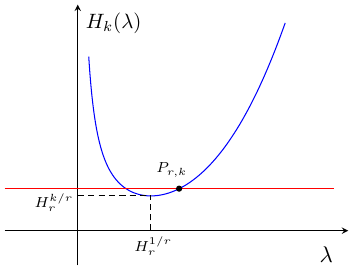}	
		\caption{Representative graph illustrating the general behavior of the family of functions $H_k$ with $k<r$, $r>1$, and $\lambda>0$. The horizontal line corresponds to $H_k (\lambda) = \frac{(n-k)}{n} \left(\frac{n H_r}{n-r}\right)^{{k}/{r}}$ and $P_{r,k}=\left(\left(\frac{nH_r}{n-r}\right)^{{1}/{r}}, \frac{(n-k)}{n} \left(\frac{n H_r}{n-r}\right)^{{k}/{r}}\right)$.} 
		\label{fig2}
	\end{figure}

\begin{figure}[ht] 
		\includegraphics[width=1.0\textwidth]{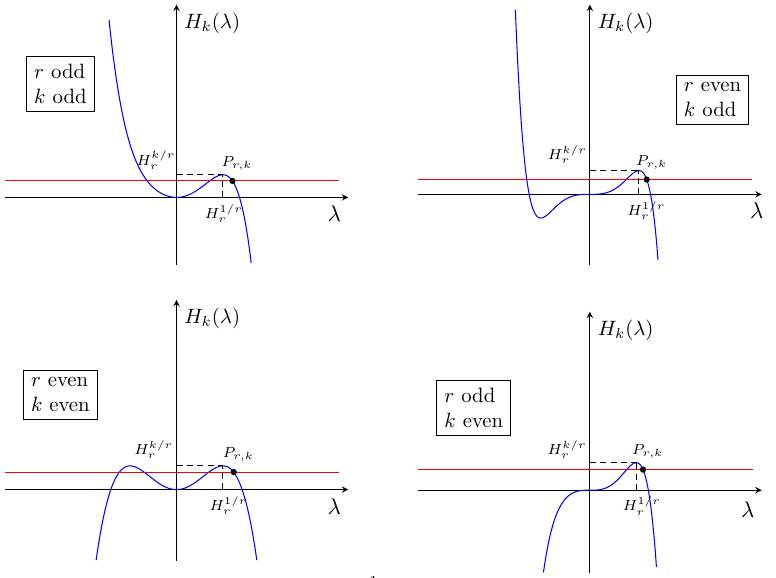}
		\caption{Representative graphs illustrating the general behavior of the family of functions $H_k$ with $k>r$, $r\geq 1$. The horizontal line corresponds to $H_k (\lambda) = \frac{(n-k)}{n} \left(\frac{n H_r}{n-r}\right)^{{k}/{r}}$ and $P_{r,k}=\left(\left(\frac{nH_r}{n-r}\right)^{{1}/{r}}, \frac{(n-k)}{n} \left(\frac{n H_r}{n-r}\right)^{{k}/{r}}\right)$.}
		\label{fig1}
	\end{figure}

	Thus,
	\begin{equation}\label{rmeancurvlambda}
		H_k(\lambda)=\frac{\lambda^{k-r}}{r}\left[kH_r-(k-r)\lambda^r\right]=\frac{kH_r\lambda^{k-r}}{r}-\frac{(k-r)\lambda^{k}}{r}.
	\end{equation}	
	Before proceeding with the proof, we briefly discuss the behavior of the function $\lambda\mapsto H_k(\lambda)$. 
	First, we have $H_k({H_r}^{1/r}) = {H_r}^{k/r}$  
	and the equation $H_k(\lambda) = \frac{(n-k)}{n}\left(\frac{n H_r}{n-r}\right)^{k/r}$ has two positive solutions for $k\neq n$, one of which is  $\lambda = \left(\frac{nH_r}{n-r}\right)^{1/r}$ (see Figure~\ref{fig2} and Figure~\ref{fig1}). When $k=n$, the solutions are $0$ and $\lambda = \left(\frac{nH_r}{n-r}\right)^{1/r}$, and in the cases odd and even $n$, the graphs are similar to 
	the second and third plots in Figure~\ref{fig1}, from left to right,  
	respectively, for arbitrary $r<n$. Furthermore, the horizontal line coincides with the $\lambda$-axis.  
 
	We also have 
	\begin{equation*}
		\lambda=\left(\frac{nH_r}{n-r}\right)^{1/r}> H_r ^{1/r}. 
	\end{equation*} 
	
	Assume that $1\leq k<r$. A straightforward computation shows that the equation $H_k(\lambda) = 0$ has just one root $\lambda = -\left(\frac{kH_r}{r-k}\right)^{1/r}$ when $r$ is odd and have no roots when $r$ is even. 
	
	Assume that $r<k\leq n$. The equation $H_k(\lambda) = 0$ has roots $\lambda = 0$ and 
	\begin{equation*}
		\begin{aligned}
			\lambda &= \pm \left(\frac{k H_r}{k-r}\right)^{1/r}, \text{ when } r \text{ is even}; \\
			\lambda &= \left(\frac{k H_r}{k-r}\right)^{1/r}, \text{ when } r \text{ is odd}. 
		\end{aligned}
	\end{equation*}	
	In any case, differentiating (\ref{rmeancurvlambda}) with respect to $\lambda$ yields  
	\begin{equation*}
		\begin{aligned}
			H'_k(\lambda) 
			= \frac{k(k-r)}{r}\lambda^{k-r-1}(H_r-\lambda^r). 
		\end{aligned}
	\end{equation*}
	Therefore, considering $\lambda>0$ on $M$, the critical point is $\lambda = {H_r}^{1/r}$. 		
		
	Proceeding with the proof of the main assertion, by Lemma~\ref{lemaHrconst}, we have two possibilities: 
	\begin{itemize}
		\item[$(i)$] $M^n$ is isometric to the cylinder $\mathbb{R}\times\mathbb{S}^{n-1}(\rho)$ with $\rho = \left(\frac{n-r}{nH_r}\right)^{1/r}$. \\
		\item[$(ii)$] 
		There are $p,q\in M$ such that 
		\begin{equation*}
			H_r ^{1/r}<\lambda(p)<\left(\frac{nH_r}{n-r}\right)^{1/r}<\lambda(q).
		\end{equation*}
	\end{itemize}
	Assuming $(i)$, equality in (\ref*{keyZ200}) and (\ref*{keyZ100}) follows immediately. 
	
	Assume now $(ii)$.  
	We claim that  
	the inequalities (\ref{keyZ200}) and (\ref{keyZ100}) hold strictly. 
	In fact, suppose that $\lambda>H_r ^{1/r}$ on $M$ and there are $p,q\in M$ satisfying $H_r ^{1/r}<\lambda(p)<\left(\frac{nH_r}{n-r}\right)^{1/r}<\lambda(q)$. 
	
	\noindent When $k>r$, by inspecting the coordinates of $P_{r,k}$ in Figure~\ref{fig1}, one has 
	\begin{equation*}
		\inf_M H_k\leq H_k(q)<\frac{(n-k)}{n}\left(\frac{nH_r}{n-r}\right)^{k/r}
	\end{equation*}
	and 
	\begin{equation*}
		\sup_M H_k\geq H_k(p)> \frac{(n-k)}{n}\left(\frac{nH_r}{n-r}\right)^{k/r}.  
	\end{equation*}  
	
	On the other hand, if $k<r$, then $r>1$ and one has $\inf_M H_k\leq H_k(p)<\frac{(n-k)}{n}\left(\frac{nH_r}{n-r}\right)^{k/r}$ and $\sup_M H_k\geq H_k(q)> \frac{(n-k)}{n}\left(\frac{nH_r}{n-r}\right)^{k/r}$, which proves the claim and the first part of Theorems~\ref*{thmP2} and \ref*{thmP3}. 
	
	Finally, to characterize the equality case, we   
	first assume that 
	\begin{equation}\label{caracterizacaosup}
		\begin{aligned}
			\sup_M H_k= \frac{(n-k)}{n}\left(\frac{nH_r}{n-r}\right)^{k/r}, \quad r\geq 1, 
		\end{aligned}
	\end{equation}
	where $\lambda$ does not vanish on $M$ when $r=1$. By Lemma~\ref*{lemaHrconst} and the previous claim, the item $ii)$ of Lemma~\ref*{lemaHrconst} implies that the estimate for $\sup_M H_k$ is strict, yielding a contradiction. Therefore, $i)$ holds and we have that  $M^n$ is isometric to $\mathbb{R}\times\mathbb{S}^{n-1}(\rho)$, with $\rho = \left(\frac{n-r}{nH_r}\right)^{1/r}$.  
	Now, assume that $1\leq r< n$ and 
	\begin{equation*}
		\begin{aligned}
			\inf_M H_k=\frac{(n-k)}{n}\left(\frac{nH_r}{n-r}\right)^{k/r}.  
		\end{aligned}
	\end{equation*}
	Note that the principal curvature $\lambda$ does not vanish on $M$ when $r=1$.  Indeed, if $r=1$ and $k\neq n$, this condition holds automatically; otherwise, the estimate in (\ref{infimozero}) implies that $\inf_M H_k \leq 0$, which contradicts the  identity above. On the other hand, in the case $r=1$ and $k=n$, this is precisely the additional hypothesis of the theorem~\ref*{thmP3}.  
	Thus, Lemma~\ref*{lemaHrconst} can be applied. As in the case of identity  $(\ref{caracterizacaosup})$, 
	Lemma~\ref*{lemaHrconst} $ii)$ cannot occur.  
	Hence, one has that Lemma~\ref*{lemaHrconst} $i)$ holds and $M^n$ is isometric to $\mathbb{R}\times\mathbb{S}^{n-1}(\rho)$ for any $1\leq r<n$, with $\rho = \left(\frac{n-r}{nH_r}\right)^{1/r}$, which completes the proofs of Theorems~\ref*{thmP2} and \ref*{thmP3}. 
	\qed		
	
	\section{Bounded higher order mean curvature}\label{section6} 
	
	\begin{Lem}\label{lemmaHrbounded}
		Let $n\geq 3$ and $1\leq r<n$. Let $M^n$ be a complete oriented hypersurface of $\mathbb{R}^{n+1}$ with two distinct principal curvatures $\mu$ and $\lambda$, where $\mu$ is simple. In the case $r=1$, also assume that $\lambda\neq 0$ on $M$. Then, if the $r$-th mean curvature $H_r$ is bounded and $\inf_{M} H_r>0$, neither   
		\begin{equation*}
			\lambda < {\lambda_1} ^{\ast}\;\text{ on }\; M \;\text{ nor }
			\lambda> \left(\frac{n\sup_{M} H_r}{n-r}\right)^{{1}/{r}} \;\text{ on }\; M       
		\end{equation*}  
		can occur, where ${\lambda_1} ^{\ast}$ is any constant satisfying  $0<{\lambda_1} ^{\ast}<(\inf_{M} H_r) ^{{1}/{r}}$.  
	\end{Lem}
	
	\begin{proof} 
		Since the $r$-th mean curvature of $M$ is given by 
		\begin{equation*}
			0< nH_r = \lambda^{r-1}[r\mu + (n-r)\lambda],  
		\end{equation*}
		we have $\lambda\neq 0$ on $M$ for $r>1$. The principal curvature $\mu$ satisfies 
		\begin{equation*}
			\mu = \mu(H_r,\lambda) = \frac{nH_r}{r\lambda^{r-1}} - \frac{n-r}{r}\lambda, \hspace{0.8cm} \left( \text{resp. } \mu(H,\lambda) = nH-(n-1)\lambda, \; \text{ if }\; r=1\right) 
		\end{equation*}
		We claim that we may always assume $\lambda>0$ on $M$ for $r\geq 1$. To this end, let us first show that when $r$ is odd, the case $\lambda<0$ on $M$ cannot occur.  
		In fact, as $r-1$ is even if $r>1$ and zero if $r=1$, we have 
		\begin{equation*}
			\mu_{\ast}(\lambda)\leq\mu(H_r,\lambda)\leq\mu^{\ast}(\lambda) \text{ on } M, 
		\end{equation*}
		where 
		\begin{equation}\label{definitionfunctionsmu}
			\displaystyle \mu_{\ast}(\lambda) = \frac{n\inf_{M} H_r}{r\lambda^{r-1}} - \frac{n-r}{r}\lambda\;\; \text{ and }\;\; \displaystyle \mu^{\ast}(\lambda) = \frac{n\sup_{M} H_r}{r\lambda^{r-1}} - \frac{n-r}{r}\lambda. 
		\end{equation}
		
		Note that both $\lambda\mapsto\mu_{\ast}(\lambda)$ and $\lambda\mapsto\mu^{\ast}(\lambda)$ are decreasing affine functions when $r=1$, and 
		\begin{equation*}
			\inf_{\lambda<0} \mu_{\ast}(\lambda) = n\inf_{M} H>0, \;\;r=1.
		\end{equation*}

		\begin{figure}[H]
			\centering 
			\includegraphics[width=0.94\textwidth]{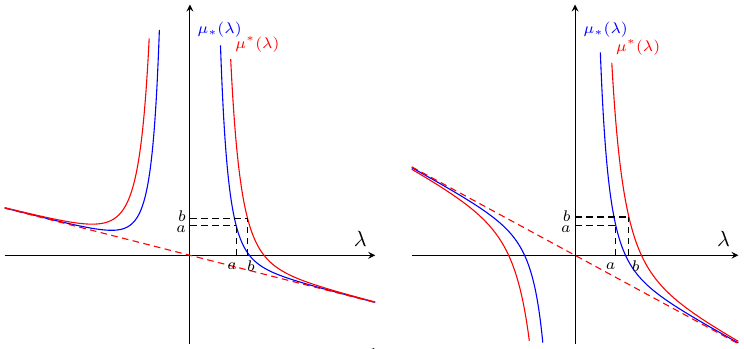} 	
			\caption{Graphs of the functions $\mu_{\ast}$ and $\mu^{\ast}$ with $r>1$, for $r$ odd (on the left) and $r$ even (on the right). In both cases, $a =  (\inf_{M} H_r) ^{1/r}$ and $b = (\sup_{M} H_r) ^{1/r}$.}
			\label{fig3}
		\end{figure}
				
		The global minimum of $\mu_{\ast}$ for $\lambda<0$ is attained at 
		\begin{equation*}
			{\lambda_0}^{\ast} = -\left(\frac{n(r-1)\inf_{M} H_r}{n-r}\right)^{{1}/{r}}, \;\; r>1
		\end{equation*}
		with $\mu_{\ast}\left({\lambda_0}^{\ast}\right)>0$. Assuming that $\lambda<0$ on $M$, from 
		\begin{equation*}
			\begin{aligned}
				\mu\geq \min_{{\lambda < 0}} \mu_{\ast}(\lambda) = \mu_{\ast}\left({\lambda_0}^{\ast}\right)>0, \hspace{0.8cm} \left( \text{resp. } \mu > n\inf_{M} H>0, \; \text{ if }\; r=1\right)
			\end{aligned}
		\end{equation*}
		we have $\Lambda^{-}\neq\emptyset$ and $\Lambda^{+}\neq\emptyset$, with $\inf \Lambda^{+}\geq \mu_{\ast}\left({\lambda_0}^{\ast}\right)>0$ (resp. $\inf \Lambda^{+}\geq n\inf_{M} H>0$, if $r=1$), which contradicts the principal curvature theorem.
		
		If $r$ is even we may assume without loss of generality that $\lambda>0$ on $M$. Therefore, we may always assume that $\lambda>0$ on $M$ for $r\geq 1$, which proves the claim. 
		Moreover, in this case,     
		\begin{equation}\label{ineq_mu1}
			\mu_{\ast}(\lambda)\leq\mu(H_r,\lambda)\leq\mu^{\ast}(\lambda) \text{ on } M, \text{ for any } 1\leq r<n.  
		\end{equation}	
		We now proceed to the main part of the proof.  
		let $\lambda^{\ast}_1$ be a constant such that $0<\lambda^{\ast}_1<(\inf_M H_r)^{1/r}$ and  	
		consider the case 
		\begin{equation*}
			0<\lambda<{\lambda_1} ^{\ast} \;\text{ on }\; M,\;\; r\geq 1.
		\end{equation*}
		Since $\lambda\mapsto\mu_{\ast}(\lambda)$ is decreasing for  $\lambda>0$ if $r\geq 1$ (see Figure~\ref{fig3}), by (\ref{ineq_mu1}) we obtain  
		\begin{equation*}
			\begin{aligned}
				\mu(H_r,\lambda)\geq \mu_{\ast}(\lambda)>\mu_{\ast}\left({\lambda_1} ^{\ast}\right)>\mu_{\ast}\left(\left(\inf_{M} H_r\right)^{1/r}\right) = \left(\inf_{M} H_r\right)^{1/r}>0. 
			\end{aligned}
		\end{equation*}
		Then, $\Lambda^{-}$ is empty. From principal curvature theorem, we must have $\overline{\Lambda}$ connected. On the other hand,  
		\begin{equation*}
			0<\lambda<{\lambda_1} ^{\ast}<\left(\inf_{M} H_r\right)^{1/r}<\mu_{\ast}\left({\lambda_1} ^{\ast}\right)<\mu_{\ast}(\lambda)\leq \mu(H_r,\lambda).   
		\end{equation*}
		Thus, there is $\epsilon>0$ such that the intervals $\left(-\epsilon, (\inf_{M} H_r)^{1/r}-\epsilon \right)$ and $\left((\inf_{M} H_r)^{1/r} +\epsilon, +\infty\right)$ are disjoint, both contain points of $\overline{\Lambda}$ and 
		\begin{equation*}
			\overline{\Lambda}\subset \left[\left(-\epsilon, \left(\inf_{M} H_r\right)^{1/r}-\epsilon \right) \bigcup \left(\left(\inf_{M} H_r\right)^{1/r} +\epsilon, +\infty\right) \right], 
		\end{equation*}
		which contradicts that $\overline{\Lambda}$ is connected. Therefore, this case cannot occur. 
		
		Considere now the case $\lambda > \left(\frac{n\sup_{M} H_r}{n-r}\right)^{{1}/{r}} \;\text{ on }\; M$. Since $\lambda\mapsto\mu^{\ast}(\lambda)$ is decreasing for  $\lambda>0$, we have  
		\begin{equation*}
			\mu(H_r,\lambda)\leq \mu^{\ast}(\lambda)<\mu^{\ast}\left(\left(\frac{n\sup_{M} H_r}{n-r}\right)^{{1}/{r}}\right) = 0. 
		\end{equation*}
		Therefore, $\Lambda^{-}$ and $\Lambda^{+}$ are both non-empty with $\displaystyle\inf \Lambda^{+}\geq \left(\frac{n\sup_{M} H_r}{n-r}\right)^{{1}/{r}}>0$, which contradicts the principal curvature theorem.	
	\end{proof}
	
	\begin{Lem}\label{lemmafundamentalform}
		Let $n\geq 3$ and $1\leq r<n$. Let $M^n$ be a complete noncompact oriented hypersurface of $\mathbb{R}^{n+1}$ with two distinct principal curvatures $\mu$ and $\lambda$, where $\mu$ is simple. In the case $r=1$, also assume that $\lambda\neq 0$ on $M$. If $M^n$ is not diffeomorphic to $\mathbb{R}^n$, the $r$-th mean curvature $H_r$ is bounded with $\inf_{M} H_r>0$, and there is a point $q\in M$ such that $(\inf_{M} \hspace{0.07cm} H_r) ^{1/r}< \lambda(q)\leq \left(\frac{n\sup_{M} H_r}{n-r}\right)^{{1}/{r}}$, then either $0<\mu(q)<\lambda(q)$, or both of the following inequalities hold: 
		\begin{equation*}
			\begin{aligned}
				\inf_M |A|^2 &\leq \left(\frac{n\sup_{M} H_r}{n-r}\right)^{2/r} \left[(n-1) + \left(\frac{n-r}{r}\right)^2\left(\frac{\inf_{M} H_r}{\sup_{M} H_r}-1\right)^2\right],  \\  
				\sup_M |A|^2&\geq (n-1)\left(\frac{n\inf_{M} H_r}{n-r}\right)^{{2}/{r}}. 
			\end{aligned}
		\end{equation*}
	\end{Lem}
	
	\begin{proof}
		By the same argument used in Lemma~\ref{lemmaHrbounded}, we may suppose that $\lambda>0$ on $M^n$ for $r\geq 1$. First, we will show that the case $\mu(q)>\lambda(q)$ cannot happen. In fact, if $\mu(q)>\lambda(q)$ then $(\mu-\lambda)(q)>0$ and $\mu>\lambda$ on $M$. 
		By Lemma~\ref{lemasectionalcurvatureCauchySchwartz}, the sectional curvature $K_M$ is positive on $M$ and  
		from Lemma~\ref{lemaPerelman}, $M$ is diffeomorphic to $\mathbb{R}^n$, which is a contradition.  
		
		Since the principal curvatures are distinct, suppose now that $\mu(q)<\lambda(q)$. For continuity, it has $\mu<\lambda$ on $M$. If $0<\mu(q)<\lambda(q)$, there is nothing to prove. Therefore, we can assume that $\mu(q)\leq 0$.  	
		In this case, we claim that 
		\begin{equation*} 
			\left(\frac{n\inf_{M} H_r}{n-r}\right)^{{1}/{r}} \leq \lambda(q)\leq \left(\frac{n\sup_{M} H_r}{n-r}\right)^{{1}/{r}},   
		\end{equation*} 
		where the left-hand side is the zero of the function $\lambda\mapsto\mu_{\ast}(\lambda)$ (see Figure \ref{fig4}). 
		Indeed, otherwise, if $(\inf_{M} \hspace{0.07cm} H_r) ^{1/r}<\lambda(q)< \left(\frac{n\inf_{M} H_r}{n-r}\right)^{{1}/{r}}$, since  $\lambda\mapsto\mu_{\ast}(\lambda)$ is decreasing for $\lambda>0$, by (\ref{ineq_mu1}) we have   
		\begin{equation*}
			0=\mu_{\ast}\left(\left(\frac{n\inf_{M} H_r}{n-r}\right)^{{1}/{r}}\right)<\mu_{\ast}(\lambda(q))\leq \mu(q).  
		\end{equation*}
		This contradition proves the claim. 
		
		Hence, assuming $\mu(q)\leq 0$ it follows that 
		\begin{equation*}
			\sup_M |A|^2\geq|A(q)|^2\geq (n-1)\lambda^2(q)\geq (n-1)\left(\frac{n\inf_{M} H_r}{n-r}\right)^{{2}/{r}},  
		\end{equation*}
		so the first part of the lemma is proved. 
		
		Now, if $\mu(q)=0$, then the infimum satisfies 
		\begin{equation*}
			\begin{aligned}
				\inf_M |A|^2\leq |A(q)|^2&= (n-1)\lambda^2(q) + \mu^2(q)\\
				&\leq (n-1)\left(\frac{n \sup_{M} H_r}{n-r}\right)^{2/r},
			\end{aligned} 
		\end{equation*}
		given that $0<\lambda(q)\leq \left(\frac{n\sup_{M} H_r}{n-r}\right)^{{1}/{r}}$. 
		
		On the other hand, assume that $\mu(q)<0$. By (\ref{ineq_mu1}), since $\mu_{\ast}\left( \left(\frac{n\sup_{M} H_r}{n-r}\right)^{{1}/{r}}\right)\leq \mu(q)<0$, we have 
		\begin{equation}\label{ineqmuast}
			\mu_{\ast}^2\left( \left(\frac{n\sup_{M} H_r}{n-r}\right)^{{1}/{r}}\right)\geq  \mu(q)^2. 
		\end{equation}
		From (\ref{definitionfunctionsmu}), 
		\begin{equation*}
			\begin{aligned}
				\mu_{\ast}(\lambda) = \frac{n \inf_{M} H_r}{r \lambda^{r-1}} - \frac{n-r}{r}\lambda.  
			\end{aligned}
		\end{equation*}
		Then, one obtains    
		\begin{equation}\label{eqmuast}
			\begin{aligned}
				\mu_{\ast}\left( \left(\frac{n\sup_{M} H_r}{n-r}\right)^{{1}/{r}}\right) 
				&= \left(\frac{n-r}{r}\right)\left(\frac{n \sup_{M} H_r}{n-r}\right)^{1/r}\left(\frac{\inf_{M} H_r}{\sup_{M} H_r}-1\right).  
			\end{aligned}
		\end{equation}
		Therefore, by (\ref{ineqmuast}) and (\ref{eqmuast}), 
		\begin{equation*}
			\begin{aligned}
				\inf_M |A|^2&\leq |A(q)|^2 = (n-1)\lambda^2(q) + \mu^2(q) \\
				&\leq (n-1)\left(\frac{n\sup_{M} H_r}{n-r}\right)^{2/r} + \left(\frac{n-r}{r}\right)^2\left(\frac{n\sup_{M} H_r}{n-r}\right)^{2/r}\left(\frac{\inf_{M} H_r}{\sup_{M} H_r}-1\right)^2\\
				&= \left(\frac{n\sup_{M} H_r}{n-r}\right)^{2/r} \left[(n-1) + \left(\frac{n-r}{r}\right)^2\left(\frac{\inf_{M} H_r}{\sup_{M} H_r}-1\right)^2\right],     
			\end{aligned}
		\end{equation*}  	
		and the conclusion of the lemma follows. 	
	\end{proof}		
	
	\section{Proof of Theorem~\ref{HrboundedFormOperator}}\label{section7}	
	
	Let ${\lambda_1}^{\ast}$ be a constant such that $0<{\lambda_1}^{\ast}<(\inf_{M} H_r)^{1/r}$ and let $\lambda$ and $\mu$ denote the distinct principal curvatures of $M^n$, where $\mu$ is simple. When $r=1$ and $\lambda$ vanishes at some point $p\in M$, one has $nH(p)=\mu(p)$ and   
	\begin{equation*}
		\begin{aligned}
			\sup_{M} |A|^2\geq |A|^2(p) = \mu^2(p)=n^2(H(p))^2\geq n^2\left(\inf_M H\right)^2,   
		\end{aligned}
	\end{equation*}
	and the estimate $(\ref{estimateB})$ follows in this case. 
	Otherwise, proceeding as in Lemma~\ref{lemmaHrbounded} we may assume that $\lambda>0$ on $M^n$ for $r\geq 1$. We shall prove that both $(\ref{estimateA})$ and $(\ref{estimateB})$ hold. In fact, by Lemma~\ref{lemmaHrbounded}, neither  
	case $\lambda < {\lambda_1}^{\ast} < (\inf_{M} H_r)^{1/r}$ on $M$ nor case  $\lambda>\left(\frac{n\sup_{M} H_r}{n-r}\right)^{{1}/{r}}$ on $M$ can occur. 
	Therefore, there exists $p,q\in M$ such that $\lambda(q)\leq \left(\frac{n\sup_M H_r}{n-r}\right)^{{1}/{r}}$ and $\lambda(p)\geq {\lambda_1}^{\ast}$. 

	\begin{figure}[H]
		\includegraphics[width=0.8\textwidth]{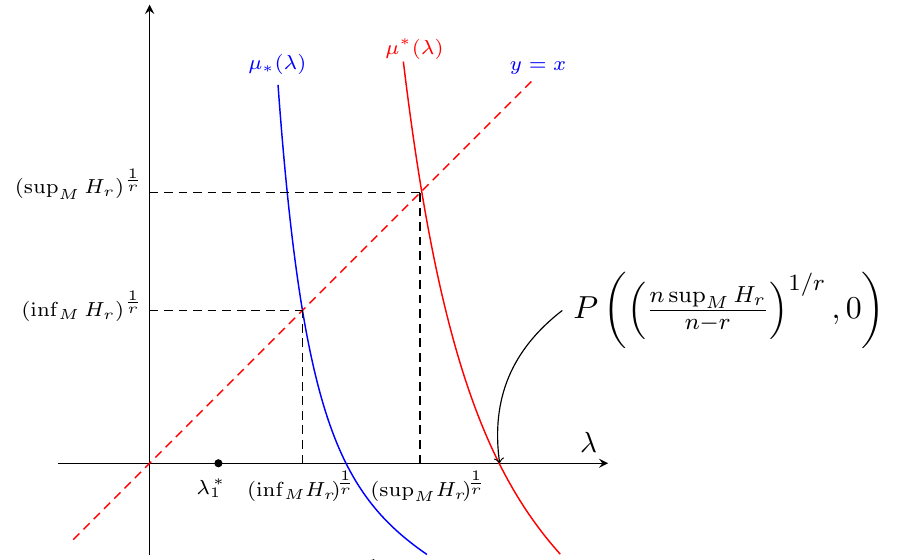}
		\caption{Graphs of the functions $\lambda\mapsto\mu_{\ast}(\lambda)$ and $\lambda\mapsto\mu^{\ast}(\lambda)$ for $1<r< n$ and $\lambda>0$.}
		\label{fig4}
	\end{figure}
	
	\noindent \textbf{Case 1.} First, we claim that the inequality  ${\lambda_1}^{\ast}\leq\lambda(p)\leq (\inf_{M} H_r)^{1/r}$ does not hold. 
	More generally, we shall prove that it is not satisfied for any $x\in M$. Indeed, if $x$ satisfies ${\lambda_1}^{\ast}\leq\lambda(x)\leq (\inf_{M} H_r)^{1/r}$, by (\ref{ineq_mu1}) we have $\mu(x)>\lambda(x)$. By continuity of principal curvatures, we also  must have $\mu>\lambda$ on $M$, because $\mu\neq \lambda$ on $M$. By Lemma~\ref{lemasectionalcurvatureCauchySchwartz}, all sectional curvatures are positive on $M$. As $M$ is noncompact, by Lemma~\ref{lemaPerelman}, $M$ is diffeomorphic to $\mathbb{R}^n$. This contradiction proves the statement. 
	
	By Case $1$, it remains only to consider  $\lambda(p)> (\inf_{M} H_r)^{1/r}$. 
	
	\noindent\textbf{Case 2.}  
	Assume that $\lambda(p)> (\inf_{M} H_r)^{1/r}$. By  applying Case $1$ at the point $q$, we distinguish two subcases (see Figure~\ref{fig4}): 		
	\begin{equation*}
		\begin{aligned}
			0<\lambda(q)<{\lambda_1}^{\ast}\quad \text{ or } \quad \left(\inf_{M} H_r\right) ^{1/r}< \lambda(q)\leq \left(\frac{n\sup_{M} H_r}{n-r}\right)^{{1}/{r}}. 
		\end{aligned}
	\end{equation*}
	\noindent\textbf{Case 2.1.} $\lambda(p)> (\inf_{M} H_r)^{1/r}$ and $0<\lambda(q)<{\lambda_1}^{\ast}$. 		
	We will prove that this case cannot occur. Indeed, by (\ref{ineq_mu1}) and by decreasing of function $\lambda\mapsto\mu_{\ast}(\lambda)$ we must have 
	\begin{equation*}
		\mu(q)\geq \mu_{\ast}(\lambda(q))>\mu_{\ast}({\lambda_1}^{\ast})\geq\mu_{\ast}\left(\left(\inf_{M} H_r\right) ^{1/r}\right) = \left(\inf_{M} H_r\right) ^{1/r}\geq {\lambda_1}^{\ast}>\lambda(q)>0. 
	\end{equation*} 
	By continuity, $\mu > \lambda>0$ on $M$. From Lemma~\ref{lemasectionalcurvatureCauchySchwartz}, 
	we have $K_M>0$ on $M$.  
	As before, Lemma~\ref{lemaPerelman} yields a contradiction, since $M$ is noncompact and not diffeomorphic to $\mathbb{R}^n$.
	
	\noindent\textbf{Case 2.2.} $\lambda(p)> (\inf_{M} H_r)^{1/r}$ and $(\inf_{M} H_r) ^{1/r}< \lambda(q)\leq \left(\frac{n\sup_{M} H_r}{n-r}\right)^{{1}/{r}}$. By Lemma~\ref{lemmafundamentalform}, either $0<\mu(q)<\lambda(q)$ holds, or both 
	\begin{equation*}
		\inf_M |A|^2 \leq \left(\frac{n\sup_{M} H_r}{n-r}\right)^{2/r} \left[(n-1) + \left(\frac{n-r}{r}\right)^2\left(\frac{\inf_{M} H_r}{\sup_{M} H_r}-1\right)^2\right]   
	\end{equation*} 
	and 
	\begin{equation*}
		\sup_M |A|^2\geq (n-1)\left(\frac{n\inf_{M} H_r}{n-r}\right)^{{2}/{r}} \hspace{5.3cm}
	\end{equation*}
	hold. If the second part holds, there is nothing to prove. 
	
	Now, assume that $0<\mu(q)<\lambda(q)$ holds.   
	Fix $x\in M$ and let $\{e_1,...,e_n\}$ be a local orthonormal frame on a neighborhood of $x$ such that 
	\begin{equation*}
		\begin{aligned}
			Ae_i=\lambda e_i,\; \text{ for }\; i=1,...,n-1\; \text{ and }\; Ae_n=\mu e_n 
		\end{aligned}
	\end{equation*}
	at $x$. 
	Consider vectors $u=\sum_{i=1}^{n}u_i e_i$ and $v=\sum_{i=1}^{n}v_i e_i$ with $|u|=|v|=1$ and $\left\langle u,v\right\rangle=0$.
	Since  $\mu<\lambda$ on $M$,  
	by Remark~\ref*{RemarklemmaAliasMelendez}, 
	because $u^2_n+v^2_n\leq 1$, we have 
	\begin{equation}\label{sectionalmulambda}
		K_M(u\wedge v) = \lambda^2+\lambda(\mu-\lambda)(u^2_n+v^2_n)\geq \lambda^2 + \lambda(\mu-\lambda) = \lambda \mu   
	\end{equation} 
	at $x$.  
	In particular, at the point $q$, we have $K_M(\sigma)>0$ for all bidimensional plane $\sigma$ in $T_q M$. Suppose that the sectional curvature $K_M$ is nonnegative for all point of $M$. By Lemma~\ref{lemaPerelman}, $M$ is diffeomorphic to $\mathbb{R}^n$, which is a contradition. 
	
	Suppose now, that $K_M(u\wedge v)<0$ for some point ${p_0}\in M$ and a plane $\sigma$ in $T_{p_0} M$ spanned by vectors $u$ and $v$.  Since $\mu<\lambda$ on $M$ and $\lambda>0$ on $M$, by (\ref{sectionalmulambda}), we must have $\mu(p_0)<\lambda(p_0)$ and 			
	$\mu(p_0)<0$. From (\ref{ineq_mu1}) (see also Figure~\ref{fig4}) and decreasing of function $\lambda\mapsto\mu_{\ast}(\lambda)$ for $\lambda>0$, 
	\begin{equation*}
		\mu(p_0)\geq \mu_{\ast}(\lambda(p_0)) \geq \mu_{\ast}\left( \left(\frac{n\inf_{M} H_r}{n-r}\right)^{1/r}\right)=0, 
	\end{equation*} 
	for $\lambda(p_0) \leq \left(\frac{n\inf_{M} H_r}{n-r}\right)^{1/r}$. Therefore, we conclude that   
	\begin{equation*}
		\lambda(p_0) > \left(\frac{n\inf_{M} H_r}{n-r}\right)^{1/r}.  
	\end{equation*}  
	From Lemma~\ref{lemmaHrbounded}, $\lambda>\left(\frac{n\sup_{M} H_r}{n-r}\right)^{1/r}$ cannot occur for all point of $M$. By continuity of $\lambda$, we have  
	\begin{equation*}
		\left(\frac{n\inf_{M} H_r}{n-r}\right)^{1/r}<\lambda(p_0)<\left(\frac{n\sup_{M} H_r}{n-r}\right)^{1/r},  
	\end{equation*}
	where the left-hand side is the zero of the function $\lambda\mapsto\mu_{\ast}(\lambda)$, or there exists $p_1\in M$ such that $\lambda(p_1) = \left(\frac{n\sup_{M} H_r}{n-r}\right)^{1/r}$.  Therefore, $p_0$ and $p_1$ satisfy the assumptions of Lemma~\ref{lemmafundamentalform}. Since  $\mu(p_0)<0$ and, on the other hand, by (\ref{ineq_mu1}), $\mu(p_1)\leq \mu^{\ast}(\lambda(p_1))=0$, we have   
	\begin{equation*}
		\inf_M |A|^2 \leq \left(\frac{n\sup_{M} H_r}{n-r}\right)^{2/r} \left[(n-1) + \left(\frac{n-r}{r}\right)^2\left(\frac{\inf_{M} H_r}{\sup_{M} H_r}-1\right)^2\right],   
	\end{equation*} 
	and 
	\begin{equation*}
		\sup_M |A|^2\geq (n-1)\left(\frac{n\inf_{M} H_r}{n-r}\right)^{{2}/{r}}. 
	\end{equation*}
	which concludes the proof of the theorem.
	\qed		
	
	\section{Applications}\label{section8}
	\subsection{An extension of Wu's theorem}\label{application1}				
	In this subsection, we extended the following result [Theorem $4.4$, p. $464$] due to Wu \cite{wu2010hypersurfaces}: 
	\begin{Teo}[Wu]\label{theoremWu}
		Let $M^n$ be a complete hypersurface of $\mathbb{R}^{n+1}$ $(n\geq 3)$ of nonzero constant mean curvature $H$ with two distinct principal curvatures $\lambda$ and $\mu$ of multiplicities $n-1$, $1$. If 
		\begin{equation*}
			|A|^2\leq \frac{n^2H^2}{n-1}, 
		\end{equation*} 
		then $|A|^2= \frac{n^2H^2}{n-1}$ and $M^n$ is isometric to 
		$\mathbb{R}\times \mathbb{S}^{n-1}\left(\frac{n-1}{n|H|}\right)$.
		On the other hand, if 
		\begin{equation*}
			|A|^2\geq n^2H^2, 
		\end{equation*}
		then $|A|^2=n^2H^2$ and $M^n$ is isometric to  $\mathbb{R}^{n-1}\times \mathbb{S}^1\left(\frac{1}{n|H|}\right)$.  
	\end{Teo}
	
	As direct consequences of Theorems~\ref{thmP1} and \ref{thmP3} we obtain Corollaries~\ref{corolarioHr} and \ref{CorolarioisometriaHr}, which combined, provide an extension of Wu's theorem. 
	\begin{Cor}\label{corolarioHr}
		Let $M^n$ be a complete oriented hypersurface of $\mathbb{R}^{n+1}$ $(n\geq 3)$ of nonnegative constant mean curvature $H$ with two distinct principal curvatures one of them being simple. If  
		\begin{equation}\label{aplicatHr}
			H_k\leq 0, 
		\end{equation}
		then $M^n$ is either isometric to the generalized cylinder $\mathbb{R}^{n-1}\times \mathbb{S}^1\left(\frac{1}{nH}\right)$ if $H\neq 0$ and $1<k\leq n$, or to the generalized cylinder $\mathbb{R}\times\mathbb{S}^{n-1}\left(\frac{n-1}{nH}\right)$ if $H\neq 0$ and $k=n$, or to the higher dimensional catenoid if $H=0$. 
	\end{Cor}  
	From   $n^2H^2=|A|^2+n(n-1)R$ and $H_2=R$ it follows that $|A|^2\geq n^2H^2$ is equivalent to $R\leq 0$. Hence, we have the inequality in (\ref{aplicatHr}) for $k=2$. Since the norm of the shape operator is independent of the choice of orientation and $n\geq 3$, we obtain the second part of Theorem~\ref{theoremWu}:     
	\begin{Cor}
		Let $M^n$ be a complete oriented hypersurface of $\mathbb{R}^{n+1}$ $(n\geq 3)$ of nonzero constant mean curvature $H$ with two distinct principal curvatures, one of them being simple. If 
		\begin{equation*}
			|A|^2\geq n^2H^2
		\end{equation*}
		then $M^n$ is isometric to the generalized cylinder $\mathbb{R}^{n-1}\times \mathbb{S}^1\left(\frac{1}{n|H|}\right)$. 
	\end{Cor} 
	
	\begin{Cor}\label{CorolarioisometriaHr}
		Let $n\geq 3$ and $1<k< n$. Let $M^n$ be a complete hypersurface of $\mathbb{R}^{n+1}$ of nonnegative constant mean curvature $H$ with two distinct principal curvatures, one of them being simple. If 
		\begin{equation}\label{segundaaplicatHr}
			H_k\geq \frac{(n-k)n^{k-1} H^k}{(n-1)^k}
		\end{equation}
		then $M^n$ is isometric to the generalized cylinder $\mathbb{R}\times\mathbb{S}^{n-1}\left(\frac{n-1}{nH}\right)$. 
	\end{Cor} 
	From $n^2H^2=|A|^2+n(n-1)R$ and $H_2=R$ it follows that   
	\begin{equation*}
		\begin{aligned}
			|A|^2\leq \frac{n^2H^2}{n-1}\;\; \iff \;\; R\geq \frac{n(n-2)H^2}{(n-1)^2},  
		\end{aligned}
	\end{equation*} 
	where the right-hand side is the inequality (\ref{segundaaplicatHr}) for $k=2$. By Corollary~\ref{CorolarioisometriaHr}, and since the norm of the shape operator is independent of the choice of orientation, we establish the first statement of Theorem~\ref{theoremWu}:    
	\begin{Cor}
		Let $M^n$ be a complete hypersurface of $\mathbb{R}^{n+1}$ $(n\geq 3)$ of nonzero constant mean curvature $H$ with two distinct principal curvatures, one of them being simple. If 
		\begin{equation*}
			|A|^2\leq \frac{n^2H^2}{n-1}
		\end{equation*}
		then $M^n$ is isometric to the generalized cylinder $\mathbb{R}\times\mathbb{S}^{n-1}\left(\frac{n-1}{n|H|}\right)$. 
	\end{Cor}
	
	\subsection{An extension of Al\'i­as-Mel\'endez's theorem}\label{application2}
	
	For $1<r<n$, Theorems~\ref{thmP2} and \ref{thmP3} can be 
	combined, in terms of $H_r$, into a single statement:  
	
	\begin{Teo}\label{thmR}
		Let $n\geq 3$ and $1< r< n$. Let $M^n$ be a complete oriented hypersurface of $\mathbb{R}^{n+1}$ with constant $r$-th mean curvature $H_r>0$ and two distinct principal curvatures, one of them being simple. If $1\leq k\leq n$ and $k\neq r$, then 	
		\begin{equation}\label{keyZ100A}
			\inf_M H_k\leq \frac{(n-k)}{n}\left(\frac{nH_r}{n-r}\right)^{k/r}\leq \sup_M H_k.
		\end{equation}
		Moreover, any two of the equality holds in (\ref{keyZ100A}) if and only if $M^n$ is isometric to the generalized cylinder $\mathbb{R}\times\mathbb{S}^{n-1}\left(\rho\right)$ with $\rho=\left(\dfrac{n-r}{nH_r}\right)^{1/r}$.
	\end{Teo} 
	A classical characterization result due to Klotz and Osserman \cite{klotzosserman1966} states that the circular cylinders are the only complete not totally umbilical surfaces in the Euclidean space $\mathbb{R}^3$ with non-zero constant mean curvature whose Gaussian curvature does not change sign. 	
	A higher-dimensional version of this theorem was recently  obtained in \cite{alias2019remarks}[Theorem $3$], as state below.  	 
	\begin{Teo*}[Al\'ias--Mel\'endez, $2019$]
		Let $n\geq 3$ and $2\leq r< n$. Let $M^n$ be a complete oriented hypersurface immersed into the Euclidean space  $\mathbb{R}^{n+1}$ with constant $r$-th mean curvature $H_r\neq 0$ and two distinct principal curvatures, one of them being simple. If its Gauss-Kronecker curvature $H_n$ does not change sign, them $H_n=0$ and $M^n$ is isometric to the generalized cylinder  $\mathbb{R}\times\mathbb{S}^{n-1}\left(\rho\right)$ with radius $\rho=\left(\dfrac{n-r}{n|H_r|}\right)^{1/r}$.
	\end{Teo*}
	
	As a first application of Theorem~\ref{thmR}, we obtain an extension of the aforementioned result. To see this, let us assume the hypothesis of above theorem.  
	From Remark \ref{remarkreven}, the case $H_r<0$ cannot occur if $r$ is even. On the other hand, by the same argument of Lemma~\ref{lemaHrconst}, we can assume that the non-simple principal curvature is positive on $M^n$, when $r$ is odd. 
	Hence, we can always assume that the non-simple principal curvature is positive on $M$ for any constant  $H_r\neq 0$. 
	When $k=n$  and the Gauss-Kronecker curvature $H_n$ does not change sign, by choosing an orientation such that $H_r>0$ and the the non-simple principal curvature is positive on $M$, Theorem~\ref{thmR} implies that either identities $\inf_M H_n= 0$ or $\sup_M H_n=0$ occur. Then, one of the equalities in (\ref{keyZ100A}) hold. From the characterization, $M^n$ is isometric to  $\mathbb{R}\times\mathbb{S}^{n-1}\left(\rho\right)$ with $\rho=\left(\dfrac{n-r}{nH_r}\right)^{1/r}$, which implies that $H_n=0$ on $M$. This concludes the assertion. 
	
	When $r$ is even, Theorem~\ref{thmR} remains true if one replaces the condition $H_r>0$ by $H_r\neq 0$ (see Remark~\ref{remarkreven}).  
	
	\begin{Cor}\label{corthmR}
		Let $n\geq 3$ and $1< r< n$, with $r$ even. Let $M^n$ be a complete oriented hypersurface of $\mathbb{R}^{n+1}$ with constant $r$-th mean curvature $H_r\neq 0$ and two distinct principal curvatures, one of them being simple. If $1\leq k\leq n$ and $k\neq r$, then $H_r>0$ and	
		\begin{equation}\label{keyZ100B}
			\inf_M H_k\leq \frac{(n-k)}{n}\left(\frac{nH_r}{n-r}\right)^{k/r}\leq \sup_M H_k.
		\end{equation}
		Moreover, any two of the equality holds in (\ref{keyZ100B}) if and only if $M^n$ is isometric to the generalized cylinder $\mathbb{R}\times\mathbb{S}^{n-1}\left(\rho\right)$ with $\rho=\left(\dfrac{n-r}{nH_r}\right)^{1/r}$.
	\end{Cor} 
	Take $k=1$ and $r=2$ in Corollary~\ref{corthmR}. 
	By changing the orientation, if necessary, we may assume that $H>0$. Hence, by the first inequality in (\ref{keyZ100B}) yields 
	\begin{equation*}
		0\leq \inf_{M} H \leq \frac{(n-1)}{n}\left(\frac{nH_2}{n-2}\right)^{1/2}. 
	\end{equation*}
	Since $H_2=R$ is a positive constant , we have
	\begin{equation*}
		\begin{aligned}
			\inf_{M} (n^2H^2) &\leq \frac{(n-1)^2nR}{n-2}. 
		\end{aligned}
	\end{equation*}
	Furthermore, (\ref{EqGauss}) implies that  
	\begin{align*}
		\inf_M |A|^2\leq \frac{(n-1)^2nR}{n-2} -n(n-1)R
		=\frac{n(n-1)}{n-2}R. 
	\end{align*}
	Analogously, the second inequality in (\ref{keyZ100B}) implies that 
	\begin{equation*}
		\begin{aligned}
			\sup_M |A|^2\geq \frac{n(n-1)}{n-2}R. 
		\end{aligned}
	\end{equation*}
	The preceding argument establishes Theorem $9$ of  \cite{alias2016hypersurfaces}, which we state below. 	
	\begin{Cor}[Al\'ias--Mel\'endez, $2016$]
		Let $M^n$ be a complete oriented  hypersurface of $\mathbb{R}^{n+1}$ ($n\geq 3$) with constant scalar curvature $R\neq 0$ and having two distinct principal curvatures, one of them being simple. Then $R>0$ and
		\begin{equation}\label{AM33}
			\inf_M |A|^2\leq \frac{n(n-1)R}{n-2}\leq \sup_M |A|^2.
		\end{equation}
		Moreover, any two of the equality holds in (\ref{AM33}) if and only if $M^n$ is isometric to the generalized cylinder $\mathbb{R}\times \mathbb{S}^{n-1}\left(\rho\right)$ with $\rho=\sqrt{\dfrac{n-2}{nR}}$.
	\end{Cor}
	
	As an immediate consequence of Theorem~\ref{thmR}, we also have the following result.
	
	\begin{Cor}\label{corolarioHrEqui}
		Let $n\geq 3$ and $1< r< n$, with $r$ even. Let $M^n$ be a complete oriented hypersurface of $\mathbb{R}^{n+1}$ with constant $r$-th mean curvature $H_r\neq 0$ and two distinct principal curvatures, one of them being simple. Then $H_r>0$. If $1\leq k\leq n$, $k\neq r$ and either	
		\begin{equation*}
			H_k\geq \frac{(n-k)}{n}\left(\frac{nH_r}{n-r}\right)^{k/r}\quad \text{or}\quad H_k\leq \frac{(n-k)}{n}\left(\frac{nH_r}{n-r}\right)^{k/r}
		\end{equation*}
		then  $M^n$ is isometric to the generalized cylinder $\mathbb{R}\times \mathbb{S}^{n-1}\left(\rho\right)$ with $\rho=\left(\dfrac{n-r}{nH_r}\right)^{1/r}$.
	\end{Cor}
	
	It follows immediately from the identity $|A|^2=n^2H^2 -n(n-1)R$ that Corollary~\ref{corolarioHrEqui} is an extension of the following result due to Cheng \cite{cheng2002complete} when $R\neq 0$: 
	
	\begin{Teo*}[{Cheng}]
		Let $M^n$ be a complete oriented hypersurface in $\mathbb{R}^{n+1}$ ($n\geq 3$) with constant (normalized) scalar curvature $R\neq 0$ with two distinct principal curvatures, one of them being simple. Then $R>0$. If either
		\begin{equation*}
			|A|^2\geq \frac{n(n-1)R}{n-2}\quad \text{or}\quad |A|^2\leq \frac{n(n-1)R}{n-2}
		\end{equation*} 
		then $M$ is isometric to $\mathbb{R}\times \mathbb{S}^{n-1}\left(\rho\right)$ with $\rho=\sqrt{\frac{n-2}{nR}}$.
	\end{Teo*}
	
	Regarding to locally conformally hypersurfaces in Euclidean spaces, another application of Corollary~\ref{corolarioHrEqui} is the following extension of Corollary $4.1$ of \cite{cheng2002complete} to positive constant scalar curvature:  
		
	\begin{Cor}
		Let $n>3$ and $1\leq r< n$. Let $M^n$ be a oriented complete locally conformally flat hypersurface of $\mathbb{R}^{n+1}$ with constant $r$-th mean curvature $H_r>0$. If $1\leq k\leq n$, $k< r$, and 
		\begin{equation}\label{desHk}
			H_k\geq \frac{(n-k)}{n}\left(\frac{nH_r}{n-r}\right)^{k/r},
		\end{equation} 
		then $M^n$ is isometric to the generalized cylinder $\mathbb{R}\times \mathbb{S}^{n-1}\left(\rho\right)$ with $\rho=\left(\dfrac{n-r}{nH_r}\right)^{1/r}$. 
	\end{Cor}
	\begin{proof}
		Since $M$ is locally conformally flat hypersurface
		of $\mathbb{R}^{n+1}$ and $n>3$, from the classical theorem of Cartan--Schouten \cite{cartan1917}, \cite{docarmomercuri1985}, \cite{schouten1921},
		$M$ has at most two distinct principal curvatures
		at each point. Moreover, if there are two
		distinct principal curvatures, one of them
		has multiplicity one. Indeed, suppose that there exists $p\in M$ at which all principal curvatures coincide, that is,
		\begin{equation*}
			\lambda_1(p)=\cdots=\lambda_n(p)=H_r^{1/r}\quad \text{and}\quad H_k(p)=H_r^{k/r}. 
		\end{equation*} 
		
		By (\ref{desHk}), we have  
		\begin{equation*}
			\begin{aligned}
				H_r^k=(H_k(p))^r\geq \frac{(n-k)^r}{n^r}\cdot \frac{n^kH_r^k}{(n-r)^k}
			\end{aligned}
		\end{equation*}
		which implies $\frac{(n-k)^r}{n^r}\cdot \frac{n^k}{(n-r)^k}\leq 1$. Hence, 
		\begin{equation*}
			\begin{aligned}
				\left(\frac{n-k}{n}\right)^{1/k}\leq \left(\frac{n-r}{n}\right)^{1/r} 
			\end{aligned}
		\end{equation*}
		and we have a contradiction, since  $x\mapsto\left(\frac{n-x}{n}\right)^{1/x}$ is a decreasing function. Thus, $M$ have two distinct principal curvatures, one of them being simple. The result follows from Corollary~\ref{corolarioHrEqui}.
	\end{proof} 
	
	\section*{Acknowledgments} 
	The first author would like to thank the Department of Mathematics of the Federal University of São Carlos for the hospitality and support. 
	
	\bibliographystyle{alpha}
	\bibliography{bibliografia}
	
\end{document}